\documentclass{birkjour}

\usepackage{lmodern}
\usepackage{amssymb,mathtools}
\usepackage{microtype,enumitem}
\usepackage[colorlinks=true,linkcolor=black,citecolor=black,urlcolor=blue]{hyperref}
\newtheorem{thm}{Theorem}[section]
\newtheorem{cor}[thm]{Corollary}
\newtheorem{lem}[thm]{Lemma}
\newtheorem{prop}[thm]{Proposition}
\theoremstyle{definition}

\theoremstyle{remark}

\newtheorem{ex}{Example}
\numberwithin{equation}{section}

\newcommand{\DA}{\mathcal D_A}
\newcommand{\Dom}{\operatorname{Dom}}
\newcommand{\HH}{\mathcal H}
\newcommand{\FF}{\mathcal F}
\newcommand{\GG}{\mathcal G}
\newcommand{\BB}{\mathcal B}

\newcommand{\RR}{\mathcal R}

\title[The Kreiss condition and weighted Ces\`aro convergence]{The Kreiss resolvent condition \\ and weighted Ces\`aro convergence\\ on Hilbert space}

\author{Witold Majdak}
\address{(corresponding author)\br
AGH University of Krakow,
Faculty of Applied Mathematics,\br
Al. A. Mickiewicza~30, 30-059 Krakow,
Poland}
\email{majdak@agh.edu.pl}

\author{Laurian Suciu}
\address{Department of Mathematics and Informatics, ``Lucian Blaga'' University of Sibiu,\br
Str. Dr. Ion Ratiu 5--7, 550012 Sibiu, Romania}
\email{laurians2002@yahoo.com}

\renewcommand{\subjclassname}{Mathematics Subject Classification (2020)}


\begin{document}

\begin{abstract}
We prove that every Kreiss bounded operator on a complex Hilbert space is uniformly Kreiss bounded and that all its unimodular rotations are mean ergodic, thereby answering two questions of Bonilla and M\"uller. We establish that, for each vector, the maximal norm of its rotated Ces\`aro means converges to the supremum of the norms of its ergodic projections. We characterize weighted limits of normalized polynomial means with weakly vanishing coboundaries, as well as uniform ergodicity on energy spaces. Finally, we show that an arbitrarily slow loss in the Kreiss bound can preclude the existence of any bounded weighted limit projection.
\end{abstract}

\maketitle

\section{The Kreiss condition and the choice of a norm for~ergodic~convergence}



Throughout the paper, $\HH$ denotes a complex Hilbert space and $\BB(\HH)$ denotes the algebra of all bounded linear operators on $\HH$. For $T\in \BB(\HH)$, we write
\[
M_n(T)=\frac1n\sum_{k=0}^{n-1}T^k\quad(n\ge1),\quad
R(\lambda,T)=(\lambda I-T)^{-1}.
\]
We distinguish the resolvent notation from the range of $T$, denoted by $\RR(T)$. Recall that an operator $T\in\BB(\HH)$ is called mean ergodic if the sequence $(M_n(T))_{n \geq 1}$ converges in the strong operator topology to an operator in $\BB(\HH)$; see, e.g.,
\cite{AlemanSuciu2016,EisnerFarkasHaaseNagel2015}. For bounded operators, weak convergence refers to convergence in the weak operator topology. Recall also that an operator $T$ is called Kreiss bounded if $\sigma(T)\subseteq\overline{\mathbb D}$ and
$K:=\sup_{|\lambda|>1}(|\lambda|-1)\|R(\lambda,T)\|<\infty.$
We call $K$ the Kreiss constant of $T$; see
\cite{BonillaMuller2021}. We say that $T$ is uniformly Kreiss bounded if there exists $C>0$ such that
\[
(|\lambda|-1)\left\|\sum_{k=0}^{N-1}\lambda^{-k-1}T^k\right\|\le C
\quad\text{for all }|\lambda|>1\text{ and }N\ge1.
\]

In \cite[Section~4]{BonillaMuller2021}, Bonilla and M\"uller raised the questions of whether an operator with $K<\infty$ can fail to be mean ergodic and whether it can fail to be uniformly Kreiss bounded. 
The first question is also the Hilbert space case of \cite[Section~6, Problem~6]{CohenCunyEisnerLin2020}.

For uniformly Kreiss bounded Hilbert space operators, $\|T^n\|/n\to0$ and mean ergodicity were obtained in \cite{BBMP}, following a question in \cite{AlemanSuciu2016}. The power estimate also holds under the ordinary Kreiss condition \cite{BonillaMuller2021,CohenCunyEisnerLin2020}, with a polynomial improvement in \cite[Theorem~1.3]{Arnold}. On reflexive spaces, strong convergence was known for means of order $\alpha>1$ \cite[Section~5]{CohenCunyEisnerLin2020}. For positive operators on complex Banach lattices, Cohen, Cuny, Eisner and Lin proved that the ordinary and uniform Kreiss conditions are equivalent \cite[Proposition~5.13]{CohenCunyEisnerLin2020}. In the theorem below, we show that the ordinary Kreiss condition implies uniform Kreiss boundedness for arbitrary operators on a complex Hilbert space. We also establish the mean ergodicity of every rotation, thereby answering both questions.

\begin{thm}\label{thm:kreiss}
Let $T\in\BB(\HH)$ be Kreiss bounded, with Kreiss constant $K$. Then there exists a constant $C_K$, depending only on $K$, such that
\begin{equation}\label{eq:kreiss-main}
 \sup_{\zeta\in\mathbb T,\ n\ge1}\|M_n(\zeta T)\|\le C_K.
\end{equation}
In particular, $T$ is uniformly Kreiss bounded. Moreover, for each $\zeta\in\mathbb T$, $M_n(\zeta T)$ converges strongly to the projection $Q_\zeta$ onto $\ker(I-\zeta T)$ along $\overline{\RR(I-\zeta T)}$.
\end{thm}
\begin{proof}
On $\ell^2(\mathbb Z;\HH)$, we define $S_T$ by $(S_T f)_j=T f_{j-1}$ and set
$C_n=\sum_{k=0}^{n-1}S_T^k$. Under the Fourier transform $f\mapsto\sum_j\zeta^jf_j$, $C_n$ acts
by multiplication by $nM_n(\zeta T)$. By Plancherel's theorem and norm continuity of the symbol,
\[
 \|C_n\|=n\sup_{\zeta\in\mathbb T}\|M_n(\zeta T)\|.
\]
We adapt the rectangular estimates of \cite[Sections~2 and~4]{Arnold}.
The key step is to sum the contributions to $C_n$ over dyadic scales. For $0<r<1$, put $\lambda=(r\zeta)^{-1}$. The identity
$(I-r\zeta T)^{-1}=\lambda R(\lambda,T)$ implies that
\[
 \|(I-rS_T)^{-1}\|
 =\sup_{|\zeta|=1}\|(I-r\zeta T)^{-1}\|\le K/(1-r).
\]
The $(j,i)$-entry of this resolvent is $r^{j-i}T^{j-i}$ for $i\le j$
and zero for $i>j$. Indeed, the Neumann series converges for $r<1$,
since $\|S_T^k\|=\|T^k\|$ and the spectral radius of $T$ is at most one.

For integer endpoints $u<v$, write $[u,v)=\{u,u+1,\ldots,v-1\}$.
The column index $i$ represents the input time, while the row index $j$ represents the output time. For finite intervals $I$ and $J$, let
$V_{J,I}$ be the matrix from
$\ell^2(I;\HH)$ to $\ell^2(J;\HH)$ whose $(j,i)$ entry
is $T^{j-i}$ if $i\le j$ and zero otherwise. If $I\cup J$ is
contained in an interval of $2m$ consecutive integers, then
\begin{equation}\label{time:rectangle}
 \|V_{J,I}\|\le d_Km, \text{ where } d_K=2e^2K.
\end{equation}
Indeed, take $r=e^{-1/m}$ and let $a=\min(I\cup J)$. Restrict the input of
$(I-rS_T)^{-1}$ to $I$ and project its output onto $J$. Multiplying
the resulting matrix on the left by $\operatorname{diag}(r^{-(j-a)})$
and on the right by $\operatorname{diag}(r^{i-a})$ gives $V_{J,I}$,
since $r^{-(j-a)}r^{j-i}r^{i-a}=1$ for $i\le j$. The diagonal factors
have norms at most $e^2$ and $1$, and $(1-r)^{-1}\le2m$. Combining these estimates gives
\eqref{time:rectangle}.

Let $E$ and $F$ be consecutive intervals of length $m$, with $E$ preceding $F$.
Suppose that $v_{k+1}=Tv_k$ whenever $k,k+1\in E\cup F$. Then $T^{j-i}v_i=v_j$
for every $i\in E$, $j\in F$. Thus $V_{F,E}(v|_E)=m\,v|_F$.
Writing $\|v\|_I^2=\sum_{i\in I}\|v_i\|^2$, we obtain
$\|v\|_F\le d_K\|v\|_E$ from \eqref{time:rectangle}. Since
$\|v\|_{E\cup F}^2=\|v\|_E^2+\|v\|_F^2$, it follows that
\begin{equation}\label{time:gain}
 \|v\|_F\le q\|v\|_{E\cup F}, \text{ where }q=d_K(1+d_K^2)^{-1/2}<1.
\end{equation}
If $J$ consists of the last $\ell$ sites of an orbit segment $J'$ of length
$2^h\ell$, then we may apply \eqref{time:gain} to successive right halves to obtain
\begin{equation}\label{time:tail}
 \|v\|_J\le q^h\|v\|_{J'}.
\end{equation}

The case $n=1$ is immediate. For $n\ge2$, the $(j,i)$-entry of $C_n$
is $T^{j-i}$ if $0\le j-i<n$ and zero otherwise. Relative to the blocks
$[kn,(k+1)n)$ of $\mathbb Z$, only the diagonal and the first
subdiagonal can be nonzero. Each diagonal block $V_{I,I}$ has norm at
most $d_Kn$ by \eqref{time:rectangle}. We estimate the subdiagonal blocks.

Translate two consecutive blocks to $[0,n)$ and $[n,2n)$. For $0\le a,b<n$
the lag from $b$ to $n+a$ is positive and is less than $n$ exactly when
$a<b$. Thus, the subdiagonal block is
\[
  (H_n)_{a,b}=
  \begin{cases}
     T^{n+a-b},&a<b,\\
     0,&a\ge b.
  \end{cases}
\]
To decompose $H_n$, let $L$ be the least power of two with $L\ge n$.
For each $0\le a<b<n$, we bisect $[0,L)$ and follow the half containing
both indices until the first split separating them. This split exists
since the final intervals are singletons. It is unique, since no descendant
then contains both indices. As a consequence, $a$ lies in the left half and $b$ in the
right half of exactly one such parent interval.

For a parent interval $[p,p+2\ell)$, write $a=p+s$ and $b=p+\ell+t$.
The block is nonempty precisely when $p+\ell<n$. Its indices satisfy
\[
 0\le s<\ell,\quad 0\le t<\min\{\ell,n-p-\ell\}.
\]
In particular, $p+1\le n+a-b=n-\ell+s-t\le n-1$.
We take $i=t$ and $j=n-\ell+s$, and identify this block with the
restriction to the indicated columns~of
\begin{equation}\label{time:square}
 W_\ell=V_{[n-\ell,n),[0,\ell)}.
\end{equation}
It follows that its norm is at most $\|W_\ell\|$. Even if the two intervals
in \eqref{time:square} overlap, every retained entry has $j>i$.

At fixed $\ell$, distinct parents are disjoint. Hence their blocks $B_p$,
extended by zero, have disjoint row sets and disjoint column sets $I_p$.
For $x\in\ell^2([0,n);\HH)$, we have
\[
 \Big\|\sum_p B_px\Big\|^2=\sum_p\|B_px\|^2
 \le\|W_\ell\|^2\sum_p\|x|_{I_p}\|^2\le\|W_\ell\|^2\|x\|^2.
\]
Let $m$ be the largest power of two with $m\le n/2$. Suppose first that $\ell\le m$ and write
$\ell=m/2^h$. For an input $f$ supported in $[0,\ell)$, we consider the whole
output on $J'=[n-m,n)$. Its first index satisfies $n-m\ge m\ge\ell$.
Consequently, every input time precedes $J'$ and, for $j\in J'$, we have
\[
 v_j=\sum_{i=0}^{\ell-1}T^{j-i}f_i.
\]
Hence $v_{j+1}=Tv_j$ whenever
$j,j+1\in J'$. The output of $W_\ell$ consists of the last $\ell$
terms of this orbit segment. Both time intervals lie in $[0,n)$, so
\eqref{time:rectangle} gives $\|v\|_{J'}\le d_Kn\|f\|_{[0,\ell)}$.
By \eqref{time:tail}, we deduce that
\begin{equation}\label{eq:block-scale}
  \|W_{m/2^h}\|\le d_K n q^h,\quad 0\le h\le\log_2 m.
\end{equation}
Since $m>n/4$ and $\ell\le L/2<n$, the only possible larger dyadic
side is~$2m$. Here we use only \eqref{time:rectangle}, which allows
overlap and gives $\|W_{2m}\|\le d_K n$. Summing the bounds over the scales, we obtain
$\|H_n\|\le d_Kn(1+\sum_{h\ge0}q^h)$.
The subdiagonal blocks are copies of $H_n$ with mutually orthogonal
input spaces and mutually orthogonal output spaces. By adding the diagonal contribution, we arrive at
\[
 \sup_{|\zeta|=1}\|M_n(\zeta T)\|=\frac{\|C_n\|}{n}
 \le d_K\bigl(2+(1-q)^{-1}\bigr)=:C_K.
\]
This proves \eqref{eq:kreiss-main}.

To see explicitly why \eqref{eq:kreiss-main} implies uniform Kreiss boundedness,
fix $|\lambda|>1$, and put $\rho=|\lambda|^{-1}$ and
$\zeta=|\lambda|/\lambda$. With $S_j=\sum_{k=0}^{j-1}(\zeta T)^k$
we have $\|S_j\|\le C_K j$. Summation by parts leads to
\[
 \left\|\sum_{k=0}^{N-1}\rho^k(\zeta T)^k\right\|
 \le C_K\left(N\rho^{N-1}+(1-\rho)\sum_{j=1}^{N-1}j\rho^{j-1}\right)
 =C_K\sum_{k=0}^{N-1}\rho^k.
\]
After multiplication by $|\lambda|^{-1}$ and summation of the geometric series, we obtain
\[
 (|\lambda|-1)\left\|\sum_{k=0}^{N-1}\lambda^{-k-1}T^k\right\|
 \le C_K(1-|\lambda|^{-N})\le C_K,
 \quad N\ge1,\ |\lambda|>1.
\]

The smallest block also provides the power estimate needed for strong
convergence. Indeed, $W_1$ has the single entry $T^{n-1}$. Setting
$h=\log_2m$ in~\eqref{eq:block-scale} and recalling $m>n/4$, we infer that
\begin{equation}\label{eq:block-power}
 \frac{\|T^{n-1}\|}{n}\le d_K q^{\log_2m}\longrightarrow0.
\end{equation}
Hence, $\|T^n\|/n\to0$. Let $\FF=\ker(I-T)$ and
$\GG=\overline{\RR(I-T)}$. The identity $M_n(T)(I-T)=(I-T^n)/n$
implies convergence to zero on $\RR(I-T)$. By~\eqref{eq:kreiss-main}, it extends to $\GG$. On $\FF$, each mean
is the identity. For $x\in\HH$, take a~weakly convergent subsequence
of the bounded sequence $M_n(T)x$, with limit~$y$. Since
$(I-T)M_n(T)x=(I-T^n)x/n\to0$, we have $y\in\FF$.
Also $x-y\in\GG$, since $x-M_n(T)x\in\RR(I-T)$ and $\GG$ is weakly closed.
Applying $M_n(T)$ to $x=y+(x-y)$, we obtain $M_n(T)x\to y$ in norm. The actions of the means on $\FF$ and $\GG$ imply that $\FF\cap\GG=\{0\}$.
We conclude that the limit is the projection $Q_1$ onto $\FF$ along $\GG$.
For each $\zeta\in\mathbb T$, the operator $\zeta T$ has the same Kreiss
constant $K$, so the same argument gives the projection~$Q_\zeta$.
\end{proof}

Theorem~\ref{thm:kreiss} identifies the limit for each fixed rotation. We now allow the rotation to vary with $n$ and ask how large a rotated mean of a given vector can be. Uniformity in the rotation parameter also arises for bounded semigroup representations \cite{Schreiber}.  In our setting, \eqref{eq:kreiss-main} gives an exact formula in the original Hilbert norm.

\begin{cor}\label{cor:vector-rotations}
Let $T \in \mathcal{B}(\HH)$ be Kreiss bounded, and let $Q_\omega$ be the ergodic projection of $\omega T$ for each $\omega\in\mathbb T$. Then, for every $x\in\HH$,
\begin{equation}\label{eq:vector-rotations}
 \lim_{n\to\infty}\sup_{\zeta\in\mathbb T}\|M_n(\zeta T)x\|
 =\sup_{\omega\in\mathbb T}\|Q_\omega x\|.
\end{equation}
\end{cor}
\begin{proof}
Let $S_{n,\zeta}=M_n(\zeta T)$ and $p_n(z)=n^{-1}\sum_{k=0}^{n-1}z^k$.
Suppose that $n_j\to\infty$ and $\zeta_j\to\omega$ in~$\mathbb T$.
For any $n$ and $\zeta$, a telescoping argument yields
\[
 S_{n,\zeta}(I-\omega T)
 =\frac{I-(\zeta T)^n}{n}+(\zeta-\omega)S_{n,\zeta}T.
\]
By \eqref{eq:block-power}, the first term tends to zero in operator norm
uniformly in $\zeta$. In view of \eqref{eq:kreiss-main}, the second term has norm
at most $|\zeta-\omega|C_K\|T\|$. It follows that
$\|S_{n_j,\zeta_j}(I-\omega T)\|\to0$.
The operators $S_{n_j,\zeta_j}$ are uniformly bounded, so they tend strongly to zero on $\overline{\mathcal R(I-\omega T)}=\ker Q_\omega$. On $\mathcal R(Q_\omega)$, the operator $T$ acts as $\bar\omega I$. From the decomposition of $x$ with respect to these two subspaces, we obtain
\begin{equation}\label{eq:vector-local}
 S_{n_j,\zeta_j}x-p_{n_j}(\zeta_j\bar\omega)Q_\omega x\longrightarrow0.
\end{equation}
To estimate the limsup, we take a subsequence $(n_j)_{j \geq 1}$ along which the suprema tend to it. For each $n_j$, a maximizing rotation exists by continuity on $\mathbb T$. A further subsequence of these rotations converges to some $\omega$. Since $|p_n|\le1$ on $\mathbb T$, we infer the upper bound from \eqref{eq:vector-local}. For the lower bound, we fix any $\omega$ and use $S_{n,\omega}x\to Q_\omega x$ from Theorem~\ref{thm:kreiss}. This completes the proof.
\end{proof}

By \eqref{eq:vector-rotations}, the rotated means of $x$ tend uniformly to zero precisely when every $Q_\omega$ annihilates $x$. For the unilateral shift $U$, this holds for all vectors. Hence $\sup_{\zeta\in\mathbb T}\|M_n(\zeta U)x\|\to0$ for each $x$, although $\|M_n(\zeta U)\|=1$ for every $n$ and $\zeta$. Indeed, $\zeta U$ is a contraction with $1$ in its approximate point spectrum.

For each fixed rotation, the means in Theorem~\ref{thm:kreiss} converge on every vector to the same limit in the original norm and in any norm $\|x\|_A=\|A^{1/2}x\|$ defined by a bounded positive injective $A$. Indeed, this property holds because $\|x\|_A\le\|A^{1/2}\|\,\|x\|$. Let us examine what may happen when the ordinary means are unbounded. The following example realizes a whole family of limit projections by varying the weight for one operator. Inner products are linear in the first variable.

\begin{ex}\label{ex:shift}
Let $(e_k)_{k\ge0}$ be the standard orthonormal basis of $\mathcal K=\ell^2(\mathbb N_0)$. Define operators $U$ and $S$ on $\mathcal{K}$ by $Ue_k=e_{k+1}$ and $Se_k=(k+2)(k+1)^{-1}e_{k+1}$. Put $v=\sum_{k\ge0}(k+1)^{-1}e_k$ and $T=I_{\mathbb C}\oplus S$. Then
\[
 S^ne_k=\frac{k+n+1}{k+1}e_{k+n},\quad
 \ker(I-S)=\{0\},\quad \ker(I-S^*)=\mathbb Cv ,
\]
where the last equality follows from the backward recurrence. For each $k$, we have $S^ne_k/n\xrightarrow{w}0$. Since $\|S^n\|=n+1$, density gives $S^n/n\xrightarrow{\mathrm{WOT}}0$. The shift $S$ and the unboundedness of its ordinary means occur in \cite[Example~4.20]{MajdakSeceleanSuciu2013}. Indeed, $\|M_n(S)e_0\|^2=n^{-2}\sum_{j=1}^n j^2$.

For $c\in\mathbb C$, define a projection $Q_c$ onto the fixed point space $\mathbb C\oplus\{0\}$ of~$T$~by
\[
 Q_c(a,g)=(a+c\langle g,v\rangle,0).
\]
Fix $0<r<1$, put $Je_k=r^k(k+1)^{-1}e_k$ and define $A_c$ by
\[
 \|(a,g)\|_{A_c}^2=|a+c\langle g,v\rangle|^2+\|Jg\|^2.
\]
This form defines a positive injective trace-class operator, since $J$ is injective and Hilbert--Schmidt and the first summand has rank one. The identities $JS=rUJ$ and $S^*v=v$ give $\|T(a,g)\|_{A_c}\le\|(a,g)\|_{A_c}$ and
\[
 \|(M_n(T)-Q_c)(a,g)\|_{A_c}
 =\|M_n(rU)Jg\|
 \le\frac{1-r^n}{n(1-r)}\,\|(a,g)\|_{A_c}.
\]
Thus every $Q_c$ occurs, even with convergence uniform on the $A_c$-unit ball.

For $T^*$, a bounded injective weight cannot give a pointwise limit represented by a bounded operator $P$ on the original space. Indeed, $M_n(S^*)g\to0$ for finitely supported $g$, since $(S^*)^kg$ is eventually zero. Injectivity forces $P(0,g)=0$ on this dense set of second components. Continuity then gives $P(0,v)=0$, whereas $T^*(0,v)=(0,v)$ forces $P(0,v)=(0,v)$.
\end{ex}

We now ask which projections can occur for a given~$T$ as $A$ varies over the weights for which $T$ is bounded in the $A$-norm. The decisive subspaces are again $\FF=\ker(I-T)$ and $\GG=\overline{\RR(I-T)}$. We show in Section~\ref{sec:exist} that, if $T^n/n\xrightarrow{\mathrm{WOT}}0$, then the Ces\`aro means have a pointwise weighted limit in $\BB(\HH)$ precisely when $\FF+\GG$ is a closed direct sum. The possible limits are all bounded projections onto $\FF$ that annihilate $\GG$. On $\FF+\GG$ every such projection sends $f+g$ to $f$. In Example~\ref{ex:shift}, this sum has codimension one, and the freedom to extend that projection to $\HH$ gives exactly the family $Q_c$. We use Friedrichs angle duality \cite{BauschkeKhanMoursi} to compare the criteria for $T$ and $T^*$, and compute the least possible norm of a limit projection. Earlier work on weighted mean ergodicity studied the role of weighted adjoints and closed-range conditions for $A$-contractions \cite{MajdakSeceleanSuciu2013,SuciuStudia2009}.

The remainder of the paper is organized as follows. In Section~\ref{sec:exist}, the weights are assumed to be bounded, positive and injective. The inner product associated with $\|\cdot\|_A$ is $\langle x,y\rangle_A=\langle Ax,y\rangle$. We say that $X$ is $A$-bounded if $\|Xx\|_A\le c\|x\|_A$ for all $x$, and denote by $\|X\|_A$ the smallest constant $c$ for which this inequality holds. For a limit $Q$, the supremum of $\|(M_n(T)-Q)x\|_A$ over the original unit ball is $\|A^{1/2}(M_n(T)-Q)\|$. Its decay to zero is mixed-norm convergence. We characterize the projections that arise as weighted limits of normalized polynomial means $S_n$ with $(I-T)S_n\to0$ weakly and, on separable spaces, determine when convergence can be achieved in the mixed norm.

In Section~\ref{sec:uniform}, we fix $A$ and pass to the energy completion. In particular, Corollary~\ref{cor:strong-energy} shows that the ergodic projection in Theorem~\ref{thm:kreiss} extends to the strong limit in energy when the means are bounded in the $A^2$-norm. For each fixed rotation, the compact-operator version of the rotation formula yields convergence of the solution gradients in the mixed Poisson problem uniformly over the unit ball of sources. 

In Section~\ref{sec:radial}, we use the resolvent to estimate the mixed-norm error and show how an arbitrarily slow loss in the Kreiss bound can rule out every bounded weighted limit projection.

\section{Choice of weights and limit projections for polynomial and Ces\`aro means}\label{sec:exist}

For each possible limit projection $Q$, we construct a weight that works for an entire class of means. Since the Ces\`aro polynomials take the value one at $1$, we are led to consider
\[
 \mathcal P_1(T)=\overline{\{p(T):p\in\mathbb C[z],\ p(1)=1\}}^{\|\cdot\|},
\]
which contains the norm-closed convex hull of the powers considered in \cite{AlemanSuciu2016}. Each $S\in\mathcal P_1(T)$ commutes with $T$, fixes $\FF$ pointwise and satisfies $(I-S)\HH\subseteq\GG$. These assertions follow first for polynomials by division by $1-z$, and then by norm closure. In particular, $QS=SQ=Q$ for every projection $Q$ onto $\FF$ with $\GG\subseteq\ker Q$.

Our construction uses the following regularization. Below, $C^*(I,T)$ denotes the unital $C^*$-algebra generated by $T$. The trace class $\mathcal S_1$ consists of compact operators between Hilbert spaces whose singular values are summable. For $X\in\mathcal S_1$, the sum of its singular values is the trace norm $\|X\|_1$.

\begin{lem}\label{lem:weight}
For each $T\in\BB(\HH)$, there exist a positive injective operator $B$ and $c>0$ such that $T^*BT\le cB$ and
\[
 R_n\xrightarrow{\mathrm{WOT}}0,\quad R_n\in C^*(I,T)
 \quad\Longrightarrow\quad \|B^{1/2}R_nx\|\longrightarrow0\quad(x\in\HH).
\]
If $\HH$ is separable, $B$ can be chosen with $B^{1/2}\in\mathcal S_1$.
\end{lem}
\begin{proof}
We first assume that $\HH$ is separable. We choose a positive injective $K$ with $K^{1/2}\in\mathcal S_1$ and fix $0<\rho<(1+\|T\|^2)^{-1}$. Let
\[
 B=\sum_{j=0}^\infty \rho^j T^{*j}KT^j.
\]
This series converges in norm, $B\ge K$, and $T^*BT=(B-K)/\rho$. The column operator
\[
 L:\HH\longrightarrow\ell^2(\mathbb N_0,\HH),\qquad
 Lx=(\rho^{j/2}K^{1/2}T^jx)_{j\ge0},
\]
is trace class. Indeed, the trace norms of its single-coordinate terms satisfy
\[
 \sum_{j\ge0}\rho^{j/2}\|K^{1/2}T^j\|_1
 \le\|K^{1/2}\|_1\sum_{j\ge0}(\sqrt\rho\,\|T\|)^j<\infty.
\]
Thus $B^{1/2}=|L|\in\mathcal S_1$. Compactness of $B^{1/2}$ implies the convergence assertion.

Next, for arbitrary $\HH$, we take a maximal orthogonal family of subspaces $\HH_\alpha=\overline{C^*(I,T)x_\alpha}$ with $x_\alpha\ne0$. Each reduces $T$ and is separable, since the words in $T,T^*$ applied to $x_\alpha$ form a countable total set. The orthogonal complement of their closed span also reduces $T$, so any nonzero vector in it would generate another such subspace. Thus $\HH=\bigoplus_\alpha\HH_\alpha$. We apply the preceding construction to each $T|_{\HH_\alpha}$ with the same $\rho$ and with $\|K_\alpha\|\le1$. The resulting $B_\alpha$ are uniformly bounded, and $B=\bigoplus_\alpha B_\alpha$ satisfies $T^*BT\le B/\rho$. Each $R_n\in C^*(I,T)$ leaves every $\HH_\alpha$ invariant. For $x=\bigoplus_\alpha x_\alpha$, the sum
\[
 \|B^{1/2}R_nx\|^2=\sum_\alpha\|B_\alpha^{1/2}R_nx_\alpha\|^2
\]
has at most countably many nonzero terms. It tends to zero by convergence on each summand and dominated convergence, since $\sup_{n \geq 1}\|R_n\|<\infty$.
\end{proof}

It turns out that the geometry of $\FF$ and $\GG$ determines which projections can occur as weighted limits of sequences in $\mathcal P_1(T)$.

\begin{thm}\label{thm:main}
Let $T\in\BB(\HH)$, let $(S_n)\subseteq\mathcal P_1(T)$ and suppose that $(I-T)S_n\to0$ in the weak operator topology. Then the following assertions are equivalent.
\begin{enumerate}[label=\textup{(\roman*)},leftmargin=*]
\item There exist a weight $A$ and $P\in\BB(\HH)$ such that $T$ is $A$-bounded and $\|(S_n-P)x\|_A\to0$ for every $x\in\HH$.
\item $\FF+\GG$ is a closed direct sum.
\end{enumerate}
The possible $P$ are exactly the bounded projections $Q$ onto $\FF$ with $QT=TQ=Q$. For each such $Q$, a single weight $A$ with $AQ=Q^*A$ works for every sequence satisfying the hypotheses. On a separable space, one can take $A^{1/2}\in\mathcal S_1$. For this choice,
\[
 \begin{aligned}
 \|A^{1/2}(S_n-Q)\|\to0
 &\quad\Longleftrightarrow\quad S_n^*(I-T^*)\to0\ \text{strongly}\\
 &\quad\Longleftrightarrow\quad \|A^{1/2}(S_n-Q)\|_1\to0.
 \end{aligned}
\]
\end{thm}

\begin{proof}
Assume (i). Since each $S_n$ fixes $\FF$, injectivity gives $P|_{\FF}=I$. For every~$x$, $S_n(I-T)x=(I-T)S_nx$ converges weakly to zero and in the $A$-norm to $P(I-T)x$. Comparing the limits after applying $A^{1/2}$ gives $P(I-T)=0$. Since $I-T$ is $A$-bounded, the same vectors converge in the $A$-norm to $(I-T)Px$, so $(I-T)P=0$. Hence, $P$ is a projection onto $\FF$ and $\GG\subseteq\ker P$. The sum is direct and closed, since $P$ recovers its first component continuously and both summands are closed.

Conversely, on the closed subspace $\FF+\GG$, the projection $f+g\mapsto f$ is bounded, by the bounded inverse theorem. Extending it by zero on $(\FF+\GG)^\perp$ gives one of the asserted projections. We take any such $Q$, choose $B$ by Lemma~\ref{lem:weight} and put
\begin{equation}\label{eq:A}
 A=Q^*BQ+(I-T)^*B(I-T).
\end{equation}
If $\|x\|_A=0$, then $(I-T)x=Qx=0$, so $x\in\FF$ and $x=Qx=0$. Also $AQ=Q^*A=Q^*BQ$, and
\[
 \|Tx\|_A^2=\|B^{1/2}Qx\|^2+\|B^{1/2}T(I-T)x\|^2
 \le\max(1,c)\|x\|_A^2.
\]
In particular, $Q$ is $A$-orthogonal, meaning that $AQ=Q^*A$, and $\|Q\|_A\le1$. For any $S\in\mathcal P_1(T)$, we have
\begin{equation}\label{eq:identity}
 \|(S-Q)x\|_A=\|B^{1/2}(I-T)Sx\|.
\end{equation}
Since $(I-T)S_n\in C^*(I,T)$, Lemma~\ref{lem:weight} yields (i) for every sequence under consideration. On a separable space, $A^{1/2}$ is the modulus of the trace-class column $x\mapsto(B^{1/2}Qx,B^{1/2}(I-T)x)$. For the operator-norm assertion, \eqref{eq:identity} leads to $\|A^{1/2}(S_n-Q)\|=\|S_n^*(I-T^*)B^{1/2}\|$. If $S_n^*(I-T^*)\to0$ strongly, then its uniform boundedness makes the convergence uniform on the relatively compact image of the unit ball under $B^{1/2}$. Conversely, norm convergence of the product to zero gives strong convergence on $\RR(B^{1/2})$, and hence on $\HH$ by density and the same uniform bound.

It remains to compare the trace norms. By \eqref{eq:identity}, $A^{1/2}(S_n-Q)$ and $B^{1/2}(I-T)S_n$ have the same modulus. If $S_n^*(I-T^*)\to0$ strongly, then $\|S_n^*(I-T^*)F\|_1\to0$ for every finite-rank $F$. Approximating $B^{1/2}$ in trace norm by such $F$ establishes the assertion, since $\sup_{n \geq 1}\|(I-T)S_n\|<\infty$. The reverse implication follows from the domination of the operator norm by the trace norm.
\end{proof}

For $S_n=M_n(T)$, the identity $(I-T)M_n(T)=(I-T^n)/n$ turns the weak decay hypothesis into weak convergence of $T^n/n$ to zero. Under a linear bound on the powers, this weak decay is also necessary for pointwise weighted convergence.

\begin{thm}\label{thm:cesaro}
Let $T\in\BB(\HH)$ satisfy $\sup_{n\ge1}\|T^n\|/n<\infty$. In both assertions below, $A$ is a weight, $T$ is required to be $A$-bounded, and $P\in\BB(\HH)$.
\begin{enumerate}[label=\textup{(\roman*)},leftmargin=*]
\item There exist $A,P$ with $\|(M_n(T)-P)x\|_A\to0$ for every $x$ if and only if $\FF+\GG$ is a closed direct sum and $T^n/n\to0$ weakly.
\item If $\HH$ is separable, then there exist $A,P$ with $\|A^{1/2}(M_n(T)-P)\|\to0$ if and only if $\FF+\GG$ is a closed direct sum and $T^{*n}/n\to0$ strongly.
\end{enumerate}
In each case, the possible limits are the projections of Theorem~\ref{thm:main}, and each is realized by a trace-class weight when $\HH$ is separable. The convergence in \textup{(ii)} can then also be achieved in trace norm. Necessity in \textup{(ii)} holds on arbitrary Hilbert spaces.
\end{thm}
\begin{proof}
Let $E_n=M_n(T)-P$. In what follows, we use the identities
\[
 (I-T)M_n(T)=\frac{I-T^n}{n},\quad
 \frac{T^n}{n}=\frac{n+1}{n}E_{n+1}-E_n+\frac{P}{n}.
\]
For the sufficiency part of (i), the first identity gives the weak convergence required in Theorem~\ref{thm:main}. In (ii), its adjoint implies that $M_n(T)^*(I-T^*)\to0$ strongly, which also implies the required weak convergence by duality.

For the necessity part of (i), the second identity enables us to conclude that $A^{1/2}T^nx/n\to0$ for each $x$. Testing against the dense range of $A^{1/2}$ and using the power bound implies that $T^n/n\to0$ weakly, so the geometric conclusion follows from that theorem. In (ii), the same identity gives $\|T^{*n}A^{1/2}/n\|\to0$. Density and the same bound ensure strong convergence on~$\HH$. The closed direct sum follows from (i), since mixed-norm convergence implies pointwise convergence.
\end{proof}

In Theorem \ref{thm:cesaro}, the power bound is relevant to the necessity part. For example, take $T=2U$ on $\ell^2(\mathbb N_0)$, where $Ue_k=e_{k+1}$ and $(e_k)_{k\ge0}$ is the standard orthonormal basis. The diagonal weight $A$, defined by $Ae_k=16^{-k}e_k$, satisfies $\|Tx\|_A=\|x\|_A/2$. Thus, the means tend uniformly to zero in the induced norm, although $\|T^n\|/n=2^n/n\to\infty$.

Two elementary consequences locate the geometric condition. If $\FF=\{0\}$, then it holds automatically and the only possible limit is zero. Moreover, weak decay of $T^n/n$ gives $\ker((I-T)^2)=\ker(I-T)$, because $(I-T)^2x=0$ implies $T^nx=x-n(I-T)x$. The block operator in the later Example~\ref{ex:log-resolvent-no-sum} shows that this kernel identity alone is insufficient.

The same $A$ and $P$ giving pointwise Ces\`aro convergence also remain valid for $M_n(T^q)$ whenever $q\ge1$ and $\sigma(T)$ contains no nontrivial $q$th root of unity. Indeed, $h_q(T)$ is invertible for $h_q(z)=\sum_{j=0}^{q-1}z^j$, and $Ph_q(T)=qP$. Thus, we have
\[
 M_n(T^q)-P=q\bigl(M_{qn}(T)-P\bigr)h_q(T)^{-1}.
\]
By applying the given convergence to $h_q(T)^{-1}x$ for each $x\in\HH$, we complete the argument.

The sum $\FF+\GG$ in Theorem~\ref{thm:cesaro} also has an operator-range description~\cite{FillmoreWilliams1971}. Indeed, the addition operator $J:\FF\oplus\GG\to\HH$ satisfies $JJ^*=P_{\FF}+P_{\GG}$, so $\FF+\GG=\RR((P_{\FF}+P_{\GG})^{1/2})$ by polar decomposition. For closed subspaces $E,F$ with $L=E\cap F$, let $c(E,F)$ be the Friedrichs cosine, defined as the supremum of $|\langle e,f\rangle|$ over $e\in E\ominus L$ and $f\in F\ominus L$ in the closed unit ball. The classical identities
\[
 c(E,F)=c(E^\perp,F^\perp),\quad
 E+F\text{ is closed}\ \Longleftrightarrow\ c(E,F)<1
\]
have a short proof in \cite[Theorems~3 and~6]{BauschkeKhanMoursi}. Their real Hilbert space formulation applies to complex subspaces by realification, since orthogonal complements agree and multiplication by a scalar of modulus one realizes the modulus of the inner product.
We use these identities to minimize the norm of the limit projection and to test whether the adjoint also admits a weighted limit.

\begin{cor}\label{cor:angle}
Let $T\in\BB(\HH)$, and suppose that $T^n/n\to0$ weakly. Then the Ces\`aro means of $T$ admit a pointwise weighted limit as in Theorem~\ref{thm:cesaro} if and only if $\FF\cap\GG=\{0\}$ and $c(\FF,\GG)<1$. If these conditions hold and $\FF\ne\{0\}$, then the least original operator norm of a possible limit is
\[
 \min_Q\|Q\|=\bigl(1-c(\FF,\GG)^2\bigr)^{-1/2}.
\]
Both $T$ and $T^*$ admit pointwise weighted limits, with possibly different weights, if and only if $\HH=\FF\dotplus\GG$. In that case, the limits on $\HH$ are uniquely $Q$ and~$Q^*$, respectively.
\end{cor}
\begin{proof}
Uniform boundedness gives the power bound in Theorem~\ref{thm:cesaro}. The angle criterion supplies closedness, and $\FF\cap\GG=\{0\}$ implies directness of $\FF+\GG$. Under these conditions, every limit agrees on $M=\FF+\GG$ with the projection $Q_M(f+g)=f$. We extend $Q_M$ by zero on $M^\perp$, obtaining $Q_M P_M$, where $P_M$ is the orthogonal projection onto $M$. This extension has norm $\|Q_M\|$ and annihilates $\GG$, so Theorem~\ref{thm:main} realizes the minimum. For $\FF\ne\{0\}$,
\[
 \|Q_M\|^{-1}
 =\inf_{\substack{f\in\FF,\ \|f\|=1\\g\in\GG}}\|f+g\|
 =\inf_{\substack{f\in\FF\\\|f\|=1}}\|(I-P_{\GG})f\|
 =\sqrt{1-\|P_{\GG}|_{\FF}\|^2}.
\]
The first equality follows from $\|Q_M(f+g)\|=\|f\|$ by scaling. Since the intersection is zero, it follows from the definition of the Friedrichs cosine that $\|P_{\GG}|_{\FF}\|=c(\FF,\GG)$. If $\FF=\{0\}$, then the sole limit is zero.

For $T^*$, the powers $T^{*n}/n$ still tend weakly to zero, but the fixed and closed coboundary spaces are now $\GG^\perp$ and $\FF^\perp$, respectively. Angle duality ensures that their sum is closed if and only if $M$ is closed. Their intersection, on the other hand, is $M^\perp$, so directness amounts to density of $M$. The criteria for $T$ and $T^*$ therefore hold together exactly when $\HH=\FF\dotplus\GG$. In this case, the range $\FF$ and kernel $\GG$ determine $Q$ uniquely, and $Q^*$ is the projection onto $\GG^\perp$ along $\FF^\perp$.
\end{proof}

In Example~\ref{ex:shift}, $\FF=\mathbb C\oplus \{0\}$ and $\GG=\{0\}\oplus v^\perp$. A bounded functional vanishing on $v^\perp$ is a scalar multiple of $\langle\,\cdot\,,v\rangle$, so the projections $Q_c$ exhaust the limits. Here, $\FF\perp\GG$ and $\|Q_c\|=(1+|c|^2\|v\|^2)^{1/2}$, which attains its minimum at $c=0$. The direct sum has codimension one, so Corollary~\ref{cor:angle} also explains why $T^*$ admits no weighted limit.

For a Kreiss bounded operator, the projection for each rotation is already determined in the original space. We may therefore keep one compact operator $J$ fixed and ask whether the mixed-norm convergence is uniform in the rotation. The local estimate in the proof of Corollary~\ref{cor:vector-rotations} determines the exact error.

\begin{cor}\label{cor:compact-rotations}
Let $T$ and $Q_\zeta$ be as in Theorem~\ref{thm:kreiss}, and let $J\in\BB(\HH)$ be compact. Then, for each fixed $\zeta\in\mathbb T$,
$\|J(M_n(\zeta T)-Q_\zeta)\|\to0$. Moreover,
\begin{equation}\label{eq:compact-rotations}
 \lim_{n\to\infty}\sup_{\zeta\in\mathbb T}\|J(M_n(\zeta T)-Q_\zeta)\|
 =\lim_{n\to\infty}\sup_{\zeta\in\mathbb T}\|JM_n(\zeta T)\|
 =\sup_{\omega\in\mathbb T}\|JQ_\omega\|.
\end{equation}
If $J$ is of trace class, then the same statements hold in trace norm.
\end{cor}

\begin{proof}
We use the notation $S_{n,\zeta}$ and $p_n$ from the proof of Corollary~\ref{cor:vector-rotations}. The Kreiss constant of $T^*$ equals that of $T$, and the ergodic projection for $\bar\omega T^*$ is $Q_\omega^*$ by weak convergence of the adjoints. Let us apply \eqref{eq:vector-local} to $T^*$ and the conjugate rotations. The resulting operators are uniformly bounded, so the convergence is uniform on the compact set $\overline{J^*B_{\HH}}$, where $B_{\HH}$ is the closed unit ball. Taking adjoints, we therefore have, whenever $n_j\to\infty$ and $\zeta_j\to\omega$,
\begin{equation}\label{eq:local-rotation}
 \big\|J\big(S_{n_j,\zeta_j}-p_{n_j}(\zeta_j\bar\omega)Q_\omega\big)\big\|\to0.
\end{equation}
This proves the assertion for fixed $\zeta=\omega$. We also have $\|JQ_\zeta\|\to0$ as $\zeta\to\omega$ through $\zeta\ne\omega$. In fact, $Q_\zeta^*$ annihilates $\mathcal R(Q_\omega^*)$ for distinct rotations, since it commutes with $T^*$ and their eigenvalues differ. On $\mathcal R(I-\bar\omega T^*)$, we use $Q_\zeta^*(I-\bar\omega T^*)=(1-\bar\omega\zeta)Q_\zeta^*$. Uniform boundedness and density imply that $Q_\zeta^*x\to0$ for every $x$, and hence the convergence is uniform on the same compact set.

Next, we choose rotations approaching either limsup in \eqref{eq:compact-rotations} and pass to a subsequence converging to $\omega$. For the uncentered means, \eqref{eq:local-rotation} and $|p_n|\le1$ yield the upper bound $\|JQ_\omega\|$. For the centered means, terms with $\zeta_j=\omega$ have error tending to zero. On the remaining terms, $\|JQ_{\zeta_j}\|\to0$, so the same upper bound follows. Conversely, for each fixed $n$, letting $\zeta\to\omega$ through $\zeta\ne\omega$ gives
\[
 \sup_\zeta\|J(S_{n,\zeta}-Q_\zeta)\|\ge\|JS_{n,\omega}\|.
\]
Letting $n\to\infty$ with $\omega$ fixed and then taking the supremum over $\omega$ gives both lower bounds. For finite-rank $J$, the two local norm limits also hold in trace norm, since all the differences have rank at most $\operatorname{rank}J$. The preceding argument then applies in trace norm. Approximation of a trace-class $J$ by finite-rank operators $J_0$ concludes the proof, because each error changes by at most $2C_K\|J-J_0\|_1$.
\end{proof}

For $J=A^{1/2}$ with $A$ compact, positive and injective, \eqref{eq:compact-rotations} gives uniform mixed-norm convergence over all rotations exactly when $T$ has no eigenvalues on $\mathbb T$. We next choose a weight for which $T$ also has a reduced adjoint. For an injective weight $A$, this means a bounded solution $T_A$ of $AT_A=T^*A$, necessarily unique \cite{MajdakSeceleanSuciu2013}. Equivalently, $T^*\RR(A)\subseteq\RR(A)$, since in that case $A^{-1}T^*A$ is everywhere defined and has closed graph.

\begin{thm}\label{thm:adjointable}
Let $T\in\BB(\HH)$, and suppose that $M_n(T)\xrightarrow{\mathrm{WOT}} P$. Then there exists a weight $A$, of trace class if $\HH$ is separable, for which $T$ is $A$-bounded and admits a reduced $A$-adjoint, $P$ is an $A$-orthogonal projection onto $\FF$, and $\|(M_n(T)-P)x\|_A\to0$ for every $x$. On a separable space, the same choice ensures mixed-norm convergence if and only if $T^{*n}/n\to0$ strongly.
\end{thm}
\begin{proof}
Weak convergence implies uniform boundedness of the means.
Taking differences of consecutive means gives $T^n/n\to0$ weakly.
The identities $(I-T)M_n(T)=M_n(T)(I-T)=(I-T^n)/n$ and $(I-M_n(T))\HH\subseteq\GG$ give $TP=PT=P$ and $x-Px\in\GG$. Since $P$ fixes $\FF$, it is the projection onto $\FF$ along $\GG$. The addition map $V:\FF\oplus\GG\to\HH$ is an isomorphism, and $V^{-1}TV=I\oplus S$, where $S=T|_{\GG}$ and $M_n(S)\to0$ weakly.

We choose $B$ from Lemma~\ref{lem:weight} for $S$ and put $H=B^{1/2}$ on $\GG$. The inequality $S^*BS\le cB$ yields a bounded $L$ with $HS=LH$, by extending $Hx\mapsto HSx$ from its dense domain. Thus $S^*H=HL^*$. Also $S$ is $H$-bounded. Indeed, for $S\ne0$, putting $C=S/\|S\|$ gives $(C^*HC)^2\le C^*H^2C\le cH^2/\|S\|^2$. Operator monotonicity of the square root establishes the claim. Finally,
\[
 \|M_n(S)g\|_H^2\le\|H M_n(S)g\|\,\|M_n(S)g\|\longrightarrow0
\]
by Lemma \ref{lem:weight} and uniform boundedness. Take any weight $C_0$ on $\FF$, of trace class in the separable case. Then
\[
 A=(V^{-1})^*(C_0\oplus H)V^{-1},\quad T_A=V(I\oplus L^*)V^{-1}
\]
have the required properties by the block identities. In the separable case, $A^{1/2}$ is compact. If $T^{*n}/n\to0$ strongly, then a telescoping argument shows that $M_n(T)^*\to0$ strongly on $\RR(I-T^*)$. By uniform boundedness, this extends to its closure $\FF^\perp=\ker P^*$. On $\RR(P^*)$, the means are the identity. Thus $M_n(T)^*\to P^*$ strongly and, by uniform boundedness, uniformly on the relatively compact image of the unit ball under $A^{1/2}$. Conversely, we may apply Theorem~\ref{thm:cesaro}\textup{(ii)}, because weak convergence of the means gives the linear power bound. This completes the proof.
\end{proof}

For Kreiss bounded $T$ on a separable $\HH$, take the trace-class weight $A$ from Theorem~\ref{thm:adjointable} for $T$. Then every rotation $\zeta T$ is $A$-bounded and has reduced adjoint $\bar\zeta T_A$. Compactness of $A^{1/2}$ yields mixed-norm convergence to~$Q_\zeta$ for each fixed rotation by Corollary~\ref{cor:compact-rotations}.

The hypothesis of Theorem~\ref{thm:adjointable} is equivalent to weak convergence of $T^n/n$ to zero together with $\sup_{n\ge1}\|M_n(T)\|<\infty$. Necessity follows from uniform boundedness and the difference of consecutive means. For the converse, a telescoping argument first shows that $M_n(T)g\xrightarrow{w}0$ on $\RR(I-T)$.
Boundedness extends this convergence to $\GG$. In particular, $\FF\cap\GG=\{0\}$. Now fix~$x$. By reflexivity, every subsequence of $(M_n(T)x)_{n \geq 1}$ has a weakly convergent subsequence, and the two identities at the start of the proof place each such limit in $\FF\cap(x+\GG)$. This set contains at most one point, which proves weak convergence.

For the weight in Theorem~\ref{thm:adjointable}, the reduced adjoint $T_A$ induces $\widetilde T^*$ on the completion. Indeed, $|\langle T_Ax,y\rangle_A|=|\langle x,Ty\rangle_A|\le\|T\|_A\|x\|_A\|y\|_A$, which implies $A$-boundedness and the adjoint identity by density. It follows that $PT_A=T_AP=P$, and
\[
 \langle (M_n(T_A)-P)x,y\rangle_A\to0, \,\,x,y\in\HH,\quad
 \|M_n(T_A)-P\|_A=\|M_n(T)-P\|_A.
\]
The scalar limit here is asserted for original vectors. One may pass to all vectors of the completion if the induced means are uniformly bounded.

The next example separates the pointwise and mixed-norm conclusions even for operators with weakly convergent means.

\begin{ex}\label{ex:aleman}
Let $S=M_z$ be the $3$-isometry on the separable analytic function space $\HH_1\subseteq H^2$ of \cite[Proposition~5.2, Lemma~5.3 and Theorem~5.4]{AlemanSuciu2016}. Its means converge weakly to zero and
\[
 \|S^nf\|_{\HH_1}\ge\sqrt{n(n-1)/2}\,\|(1-z)f\|_{H^2}.
\]
For $f\ne0$, this lower bound rules out norm convergence of $S^nf/n$ to zero and, by the identity for consecutive means, norm convergence of $M_n(S)f$. Even the weight $A_0=(I-S)^*(I-S)$ gives $\liminf_{n \to \infty}\|M_n(S)f\|_{A_0}\ge\|(1-z)f\|_{H^2}/\sqrt2$. To find a suitable weight, consider the adjoint. The continuous embedding $\HH_1\subseteq H^2$ makes every point evaluation continuous, and its representing vector satisfies $S^*k_w=\bar w k_w$ for $|w|<1$. The adjoint means tend to zero on the span of these vectors, hence everywhere by density and uniform boundedness. Taking consecutive means now gives $S^{*n}/n\to0$ strongly. By Theorem~\ref{thm:adjointable}, there is a trace-class weight for which $S$ admits a reduced adjoint and $\|A^{1/2}M_n(S)\|\to0$.

For $T=S^*$, the identity weight already implies strong convergence of the means to zero. However, $T^{*n}/n=S^n/n$ fails to converge strongly to zero. Hence Theorem~\ref{thm:cesaro}\textup{(ii)} rules out mixed-norm convergence for every injective weight making $T$ bounded in its norm.
\end{ex}

We now illustrate in the following example that the reduced adjoint in Theorem~\ref{thm:adjointable} depends on the weight, even for the ordinary unilateral shift.

\begin{ex}\label{ex:noadj}
Let $(e_k)_{k\ge0}$ be the standard orthonormal basis of $\ell^2(\mathbb N_0)$. Define operators $U$ and $J$ on $\ell^2(\mathbb N_0)$ by $Ue_k=e_{k+1}$ and $Je_k=r^ke_k$, where $0<r<1$. Then $JU=rUJ$. For the weight $J^2$, the reduced adjoint of $U$ is $r^2U^*$. Instead, take $A=(I-U)^*J^2(I-U)$. Since $I-U$ is injective and $J$ is Hilbert--Schmidt, $A$ is a trace-class weight. We still have $\|Ux\|_A=r\|x\|_A$, because $I-U$ commutes with $U$. Hence, $\|M_n(U)\|_A\le (1-r^n)/(n(1-r))\to0$.

Since $J(I-U)=(I-rU)J$, we have $A=JKJ$, where $K=(I-rU)^*(I-rU)$ is invertible. A bounded solution of $AX=U^*A$ would give
\[
 JX=rK^{-1}U^*KJ.
\]
Here, $Je_0=e_0$, $U^*Ke_0=-re_0$, and $K^{-1}e_0=(I-rU)^{-1}e_0=\sum_{k\ge0}r^ke_k$. Thus, $JXe_0=-r^2\sum_{k\ge0}r^ke_k$, whose formal preimage under $J$ is the constant sequence with value $-r^2$, contradicting the fact that $Xe_0\in\ell^2$.
\end{ex}

\section{Uniform Ces\`aro convergence on energy spaces and comparison of weights}\label{sec:uniform}

In Section~\ref{sec:exist}, we chose the weight $A$ to realize a prescribed projection $Q$ on $\HH$ as a weighted limit of the means. We now fix $A$, which may be unbounded, and study the Ces\`aro means of the induced operator $\widetilde T$ on the energy completion~$\mathcal K_A$.

A positive injective selfadjoint operator $A$ defines the energy norm $\|x\|_A=\|A^{1/2}x\|$ on its form domain $\DA=\Dom A^{1/2}$. Since $\Dom A$ is a core for $A^{1/2}$, completing $\DA$ in this norm yields the same space $\mathcal K_A$ as completing $\Dom A$ in \cite[Proposition~2.1 and Remark~2.3(a)]{CojuhariGheondea2005}. Let $W_A:\DA\to\mathcal K_A$ be the canonical isometry with dense range. The map $x\mapsto A^{1/2}x$ identifies this completion with $\HH$, since $\RR(A^{1/2})$ is dense in $\mathcal H$. An operator $X\in\BB(\HH)$ is \textit{$A$-bounded} if it preserves $\DA$ and satisfies $\|Xx\|_A\le c\|x\|_A$ for all $x\in\DA$. The least such $c$ is denoted by $\|X\|_A$ and equals the norm of the induced operator $\widetilde X$ on $\mathcal K_A$. For an $A$-bounded $T$, the extension is determined by $\widetilde T W_Ax=W_ATx$ for $x\in\DA$. Hence $M_n(\widetilde T)W_Ax=W_AM_n(T)x$ on the same domain. We say that $T$ is \textit{uniformly $A$-Ces\`aro ergodic} if $M_n(\widetilde T)$ converges in operator norm on $\mathcal K_A$.

In Example~\ref{ex:shift}, the means converge to $Q_c$ uniformly on the $A_c$-unit ball. To illustrate how the choice of unit ball affects convergence, consider the unilateral shift $U$ with $A=(I-U)^*(I-U)$. Then $\|x\|_A=\|(I-U)x\|$, and by telescoping, we obtain
\[
 \sup_{\|x\|\le1}\|M_n(U)x\|_A=\frac{\|I-U^n\|}{n}\le\frac{2}{n}.
\]
On the energy unit ball, the supremum equals $\|M_n(U)\|=1$ for every~$n$. Indeed, $M_n(U)$ commutes with $I-U$, whose range is dense, because we have $\ker(I-U^*)=\{0\}$.

We now investigate when a prescribed weight yields uniform convergence on its energy unit ball. In the original norm, under $\|T^n\|/n\to0$, the criterion is closedness of $\RR(I-T)$ \cite{Lin1974}. Its relation to uniform convergence of the Abel averages is treated in \cite{LinShoikhetSuciu2015}. We formulate the corresponding criterion for the energy norm on the form domain of $A$.

For bounded $A$, the map $x\mapsto Ax$ realizes $\mathcal K_A$ as $\RR(A^{1/2})$ with its range norm \cite{AriasCorachGonzalez2009,CorachMaestripieriStojanoff2006}. In this case, $E\in\BB(\mathcal K_A)$ comes from some $P\in\BB(\HH)$ exactly when $EW_A\HH\subseteq W_A\HH$. Indeed, $P=W_A^{-1}EW_A$ is then everywhere defined, and its graph is closed in the original norm, since $W_A$ is bounded and injective.

For $A$-bounded $T$ and $P$, pointwise $A$-convergence of $M_n(T)$ to $P$ on $\DA$ extends to strong convergence on $\mathcal K_A$ exactly when $\sup_{n \geq 1}\|M_n(T)\|_A<\infty$, by density and uniform boundedness. For bounded $A$ and a projection $P$, the identity $AP=P^*A$ is equivalent to $\RR(P)\perp_A\ker P$, by expanding $x=Px+(I-P)x$. In this case, $\|Px\|_A\le\|x\|_A$ and the induced projection is orthogonal. Conversely, the orthogonality of the induced projection implies $AP=P^*A$ by density \cite{CorachMaestripieriStojanoff2001}.

For a prescribed limit on $\HH$, the Poincar\'e constant controls the error even for oblique projections.

\begin{thm}\label{thm:uniform}
Let $T\in\BB(\HH)$ be $A$-bounded, where $A$ is a positive, injective, selfadjoint operator. Suppose that $P\in\BB(\HH)$ is a projection preserving $\DA$ and $PT=TP=P$. Then the following conditions are equivalent.
\begin{enumerate}[label=\textup{(\roman*)},leftmargin=*]
\item $P$ is $A$-bounded and $\|M_n(T)-P\|_A\to0$.
\item $\|T^n\|_A/n\to0$ and there exists a constant $C$ such that
\begin{equation}\label{eq:poincare}
 \|(I-P)x\|_A\le C\|(I-T)x\|_A,\quad x\in\DA.
\end{equation}
\end{enumerate}
In this case, $\|M_n(T)-P\|_A\le C\|I-T^n\|_A/n$.
\end{thm}
\begin{proof}
Assume (i). The difference of consecutive means gives $\|T^n\|_A/n\to0$. Choose $m$ with $\|M_m(T)-P\|_A<1/2$. For $x\in\DA$, put $y=(I-P)x$. Then we have $Py=0$, so $\|y\|_A\le2\|(I-M_m(T))y\|_A$. The polynomial $1-M_m(z)$ is divisible by $1-z$, say with quotient $h(z)$. Since $(I-T)y=(I-T)x$, this yields \eqref{eq:poincare} with $C=2\|h(T)\|_A$. Conversely, \eqref{eq:poincare} implies $A$-boundedness of $I-P$ and $P$. 
It remains to apply it to $M_n(T)x$ and use $PM_n(T)=P$ and $(I-T)M_n(T)=(I-T^n)/n$ to obtain the asserted bound.
\end{proof}

For the particular weight \eqref{eq:A}, inequality \eqref{eq:poincare} with $P=Q$ is equivalent to $\|B^{1/2}(I-T)x\|\le C\|B^{1/2}(I-T)^2x\|$. To see this, observe that its two sides are obtained by applying the definition of $A$ to $(I-Q)x$ and $(I-T)x$, respectively.

For bounded $A$, suppose $P$ is an $A$-orthogonal projection with $PT=TP=P$ and $\|Ty\|_A\le r\|y\|_A$ on $\ker P$, where $0\le r<1$. Then
\[
 \|M_n(T)-P\|_A\le\frac{1-r^n}{n(1-r)}.
\]
Indeed, $M_n(T)-P=M_n(T)(I-P)$, the kernel is invariant, and $\|I-P\|_A\le1$.

The following example shows that a pointwise limit on $\HH$ can fail the $A$-boundedness required by the uniform criterion.

\begin{ex}\label{ex:PnotA}
Let $\HH=\bigoplus_{j\ge2}\mathbb C^2$ and set, on the $j$th block,
\[
 T_j=\begin{pmatrix}1&0\\0&1-j^{-1}\end{pmatrix},\quad
 J_j=\begin{pmatrix}1&1\\0&j^{-1}\end{pmatrix},\quad
 Q_j=\begin{pmatrix}1&0\\0&0\end{pmatrix}.
\]
Let $T=\bigoplus_{j \geq 2} T_j$, $J=\bigoplus_{j \geq 2} J_j$, $Q=\bigoplus_{j \geq 2} Q_j$, and $A=J^*J$. Since $J$ is bounded and injective, $A$ is a weight. For the contraction $T$, the means $M_n(T)$ converge strongly to $Q$ in the original norm. Since $A$ is bounded, this also gives pointwise convergence in $\|\cdot\|_A$. To check $A$-boundedness of $T$, let us compute
\[
 J_jT_jJ_j^{-1}=\begin{pmatrix}1&-1\\0&1-j^{-1}\end{pmatrix},
\]
whose norm is bounded independently of $j$. For $Q$, take the vector $x_j=(-1,1)$ supported in the $j$th block. Then
\[
 \|x_j\|_A=j^{-1},\quad \|Qx_j\|_A=1.
\]
Consequently, $Q$ is unbounded in the $A$-norm.
\end{ex}

As the following result shows, we can also characterize uniform $A$-Ces\`aro ergodicity without prescribing a limit on $\HH$.

\begin{prop}\label{prop:intrinsic}
Let $A$ be a positive injective selfadjoint operator on $\HH$, and let $T\in\BB(\HH)$ be $A$-bounded. For $x\in\DA$, put
\[
 d_A(x)=\lim_{\varepsilon\downarrow0}\inf\{\|x-y\|_A:y\in\DA,\ \|(I-T)y\|_A<\varepsilon\}.
\]
Then $T$ is uniformly $A$-Ces\`aro ergodic if and only if $\|T^n\|_A/n\to0$ and $d_A(x)\le C\|(I-T)x\|_A$ for all $x\in\DA$ and some $C$.
\end{prop}
\begin{proof}
For $x\in\DA$, let $z=W_Ax$. We show that $d_A(x)=\operatorname{dist}(z,\ker(I-\widetilde T))$. To obtain the upper bound, we approximate the orthogonal projection of $z$ onto $\ker(I-\widetilde T)$ by elements of $W_A\DA$. Their images under $I-\widetilde T$ tend to zero. For the reverse inequality, we choose $z_j=W_Ay_j$ with $\|(I-\widetilde T)z_j\|<1/j$ and $\|z-z_j\|\to d_A(x)$. The sequence $(z_j)_{j \geq 1}$ is bounded, so it has a weakly convergent subsequence. Its limit belongs to $\ker(I-\widetilde T)$, and the weak lower semicontinuity of the norm gives the required lower bound.

By continuity, the distance inequality extends from $W_A\DA$ to the completion, where it says that $I-\widetilde T$ is bounded below on $(\ker(I-\widetilde T))^\perp$. This is equivalent to closedness of $\RR(I-\widetilde T)$. Due to the uniform ergodic theorem~\cite{Lin1974}, the assertion follows, and the limit is identified as the projection onto $\ker(I-\widetilde T)$ along $\RR(I-\widetilde T)$.
\end{proof}

The one-sided ergodic Hilbert transform provides another criterion \cite{CohenLin2026}. Under the condition $\|\widetilde T^n\|/n\to0$, the closedness of $\RR(I-\widetilde T)$ is equivalent to the convergence of $\sum_{k\ge1}\widetilde T^ky/k$ for every $y\in\overline{\RR(I-\widetilde T)}$. Changing the starting index of the Ces\`aro means modifies them by $(\widetilde T^n-I)/n$, which tends to zero in norm.

The next example illustrates that, even for a trace-class weight, the limit on the completion can have no bounded representative on $\HH$.

\begin{ex}\label{ex:nonlift}
Let us consider the shift $S$, the vector $v$ and the diagonal operator~$J$ from Example~\ref{ex:shift}, now on $\mathcal K$ alone. The operator $A=J^2+v\otimes v$, where $(v\otimes v)x=\langle x,v\rangle v$, is a trace-class weight. The isometry from $(\mathcal K,\|\cdot\|_A)$ given~by
\[
 Wx=(\langle x,v\rangle,Jx)\in\mathbb C\oplus\mathcal K
\]
intertwines $S$ with $I\oplus rU$. Its range is dense. Indeed, $(a,y)\perp W\mathcal K$ implies $Jy=-av$. Thus $y_k=-ar^{-k}$, which forces $a=0$ and $y=0$. Consequently, $S$ is an $A$-contraction, and even the powers of the induced operator converge in norm to $E(a,y)=(a,0)$, with error $r^n$. However, $EWe_0=(1,0)\notin W\mathcal K$, since $J$ is injective. The uniform Ces\`aro limit on the completion therefore has no representative on the original space.
\end{ex}

Note that eigenvalues accumulating at $1$ provide a spectral obstruction to uniform ergodicity.
If $T$ has eigenvalues $\lambda\ne1$ tending to $1$, with corresponding eigenvectors in $\DA$, each such vector induces a nonzero eigenvector on $\mathcal K_A$. A uniform ergodic projection $E$ must annihilate it because $E\widetilde T=E$. For each fixed $n$, we would then have
\[
 \|M_n(\widetilde T)-E\|\ge |M_n(\lambda)|\longrightarrow1 \quad \text{as }\lambda\to 1.
\]
In particular, the backward shift $U^*$ admits no bounded injective weight giving uniform ergodicity, although its powers tend strongly to zero.

For $0<r<1$, consider the unbounded diagonal weight $Ae_k=r^{-2k}e_k$ on~$\ell^2(\mathbb N_0)$. Its form domain consists of the sequences with $\sum_{k\ge0}r^{-2k}|x_k|^2<\infty$. The mapping $x\mapsto A^{1/2}x$ defines a unitary operator from this energy space onto $\ell^2$, which carries $U^*$ to $rU^*$. Consequently, we have
\[
 \|M_n(U^*)\|_A=\frac{1-r^n}{n(1-r)}.
\]
The upper bound follows from the geometric sum, while equality follows by testing the model on $(1,t,t^2,\ldots)$ and letting $t\uparrow1$. In the original space, the eigenvector $(1,\lambda,\lambda^2,\ldots)$ belongs to $\DA$ precisely when $|\lambda|<r$.

For a bounded, injective operator $J$ with dense range satisfying $JT=RJ$, the weight $J^*J$ realizes $R$ as the induced operator. In particular, if $R$ is power bounded and quasi-compact, the means converge on the completion with error $O(1/n)$. Indeed, if $1 \in \sigma(R)$, then it is an isolated pole with semisimple eigenspace. On the complementary spectral subspace, the telescoping identity and invertibility of $I-R$ determine the rate.

To compare $A$ with $A^2$, we interpolate between the original norm and the $A^2$-seminorm. This argument also applies when $A\ge0$ is nonzero but not injective. For bounded $A$, the induced operators then act on the completions of $\HH/\ker A$ in the respective norms.

\begin{prop}\label{prop:interpolation}
Let $A\in\BB(\HH)$ be a nonzero positive operator and let $X\in\BB(\HH)$ be $A^2$-bounded. Then $X$ is $A$-bounded and
\begin{equation}\label{eq:interpolation}
 \|X\|_A^2\le\|X\|\,\|X\|_{A^2}.
\end{equation}
If $A$ is injective, $X$ also admits a reduced $A$-adjoint. If $T$ is $A^2$-bounded and $\sup_{n \geq 1}\|M_n(T)\|<\infty$, then uniform $A^2$-Ces\`aro ergodicity implies uniform $A$-Ces\`aro ergodicity. For arbitrary $T,P\in\BB(\HH)$, pointwise $A$-convergence of the means to $P$ implies pointwise $A^2$-convergence to $P$. The converse holds if $\sup_{n \geq 1}\|M_n(T)\|<\infty$. If $\RR(A)$ is closed, then the two seminorms are equivalent, as are boundedness and uniform ergodicity for the two weights.
\end{prop}
\begin{proof}
For $X\ne0$, let $C=X/\|X\|$. Since $CC^*\le I$, it follows that
\[
 (C^*AC)^2\le C^*A^2 C\le \|C\|_{A^2}^2 A^2.
\]
Taking square roots, we obtain $C^*AC\le\|C\|_{A^2}A$. After rescaling, we arrive at $X^*AX\le\|X\|\,\|X\|_{A^2}A$, which proves \eqref{eq:interpolation}. If $A$ is injective, then $Ax\mapsto AXx$ extends by $A^2$-boundedness to $L\in\BB(\HH)$, so $X^*A=AL^*$. For the uniform assertion, \eqref{eq:interpolation} ensures that $T$ is bounded with respect to both seminorms. It follows that $T$ preserves their common kernel and induces bounded operators on both completions. Setting $K_0=\sup_{n \geq 1}\|M_n(T)\|$, we apply \eqref{eq:interpolation} to the differences to obtain
\[
 \|M_n(T)-M_m(T)\|_A^2\le 2K_0\|M_n(T)-M_m(T)\|_{A^2}.
\]
Thus, the means are Cauchy on the $A$-completion and converge there in operator norm by completeness. For the pointwise claim, we set \mbox{$y=(M_n(T)-P)x$} and use
\[
 \|y\|_{A^2}\le\|A\|^{1/2}\|y\|_A,\quad
 \|y\|_A^2\le\|y\|\,\|y\|_{A^2}.
\]
The first inequality suffices for the forward implication. For the reverse implication, the second one applies since $\|(M_n(T)-P)x\|\le(K_0+\|P\|)\|x\|$. When $\RR(A)$ is closed, $A|_{(\ker A)^\perp}$ is bounded below by some $a>0$. Thus, $aA\le A^2\le\|A\|A$, so the corresponding quotient norms and induced operator norms are equivalent.
\end{proof}

For a possibly unbounded positive selfadjoint operator $A$, the energy domains for $A$ and $A^2$ are $\DA$ and $\Dom A$, respectively. In each case we take the quotient by $\ker A$ before completing. Suppose that $X\in\BB(\HH)$ preserves $\Dom A$ and $\|AXx\|\le M\|Ax\|$ there. This bound makes $Ax\mapsto AXx$ well defined on $\RR(A)$. We extend it continuously to $\overline{\RR(A)}$ and by zero on $\ker A$ to obtain $L\in\BB(\HH)$ with $\|L\|=\|X\|_{A^2}$. For $x,y\in\Dom A$,
$\langle Ax,Xy\rangle=\langle x,AXy\rangle=\langle L^*x,Ay\rangle$.
We may therefore apply \cite[Lemma~3.4 and (3.7)]{CojuhariGheondea2005} with both weights equal to $A$ and the operator pair $X,L^*$. This leads to
\[
 \|A^{1/2}Xx\|^2\le r(L^*X)\|A^{1/2}x\|^2
 \le\|X\|\,\|X\|_{A^2}\|A^{1/2}x\|^2, \quad x\in\Dom A,
\]
where $r(\cdot)$ denotes the spectral radius. For $x\in\DA$, let us take the spectral truncations $x_k=\mathbf1_{[0,k]}(A)x\in\Dom A$. Then $x_k\to x$ and $A^{1/2}x_k\to A^{1/2}x$. Applying the estimate to $x_k-x_l$ shows that $(A^{1/2}Xx_k)_{k \geq 1}$ is a Cauchy sequence. Since $Xx_k\to Xx$ in $\HH$ and $A^{1/2}$ is closed, $Xx\in\DA$ and $A^{1/2}Xx_k\to A^{1/2}Xx$. Taking limits extends \eqref{eq:interpolation} to the form domain and its quotient by $\ker A$.

For $A^2$-bounded $T$ with $K_0=\sup_{n \geq 1}\|M_n(T)\|<\infty$, the Cauchy estimate in Proposition~\ref{prop:interpolation} now applies to unbounded weights as well. If the means converge on $\mathcal K_{A^2}$ in operator norm with error $e_n$, then letting $m\to\infty$ in that estimate implies convergence on $\mathcal K_A$ with error at most $\sqrt{2K_0e_n}$. Likewise, for a bounded sequence $(y_n)$ in $\HH$ with $y_n\in\Dom A$, the inequality $\|A^{1/2}y_n\|^2\le\|y_n\|\,\|Ay_n\|$ transfers decay from $Ay_n$ to $A^{1/2}y_n$.

For a Kreiss bounded $T$, Theorem~\ref{thm:kreiss} gives $\sup_{n \geq 1}\|M_n(\zeta T)\|\le C_K$ for every $\zeta\in\mathbb T$. Thus, uniformity in $\zeta$ of the operator-norm convergence passes from $A^2$ to $A$. The same interpolation identifies the strong limit on $\mathcal K_A$. Boundedness of the means in the $A^2$-norm suffices to carry the ergodic projection from Theorem~\ref{thm:kreiss} to the completion.

\begin{cor}\label{cor:strong-energy}
Let $T\in\BB(\HH)$ be Kreiss bounded with constant $K$, and let $Q$ be its ergodic projection. Suppose that $A$ is a positive injective selfadjoint operator, possibly unbounded, and $T$ is $A^2$-bounded with $B=\sup_{n\ge1}\|M_n(T)\|_{A^2}<\infty$. Then $Q$ is $A$-bounded and $M_n(\widetilde T)$ converges strongly to $\widetilde Q$ on $\mathcal K_A$. Moreover, $\|T^n\|_A/n=O(n^{-\varepsilon_K/2})$, where $\varepsilon_K>0$ is any exponent such that $\|T^n\|/n=O(n^{-\varepsilon_K})$.
\end{cor}

\begin{proof}
By Theorem~\ref{thm:kreiss} and \eqref{eq:interpolation}, $\|M_n(T)\|_A\le\sqrt{C_K B}$. For $x\in\Dom A$, put $y=(M_n(T)-M_m(T))x$. As $n,m\to\infty$, we have $\|y\|\to0$ and $\|Ay\|\le 2B\|Ax\|$. Hence, $\|y\|_A^2\le\|y\|\,\|Ay\|\to0$. Density of $\Dom A$ in $\mathcal K_A$ and the uniform bound imply strong convergence on $\mathcal K_A$. For $x\in\DA$, the vectors $M_n(T)x$ tend to $Qx$ in $\HH$ and $A^{1/2}M_n(T)x$ are Cauchy there. Closedness of $A^{1/2}$ implies that $Qx\in\DA$ and $\|M_n(T)x-Qx\|_A\to0$. In particular, $\|Qx\|_A\le\sqrt{C_K B}\,\|x\|_A$, which identifies the limit on the completion.

Finally, $T^n=(n+1)M_{n+1}(T)-nM_n(T)$ yields $\|T^n\|_{A^2}\le(2n+1)B$. By \eqref{eq:interpolation}, we have
\[
 \left(\frac{\|T^n\|_A}{n}\right)^2
 \le (2+1/n)B\,\frac{\|T^n\|}{n}.
\]
The estimate \eqref{eq:block-power}, with $m>n/4$, leads to the required positive exponent.
\end{proof}

Now let us consider the Poisson equation on a smooth, bounded, connected domain $\Omega$, with zero Dirichlet data on a relatively open boundary portion $\Gamma$ of positive surface measure and zero Neumann data on the rest. The mixed Laplacian $A=-\Delta$ is associated with the form $\|\nabla u\|_2^2$ on $V=\{u\in H^1(\Omega):u|_\Gamma=0\}$ \cite[Section~2.3]{CojuhariGheondea2005}. By the Poincar\'e inequality, $A\ge\lambda_1 I$ for some $\lambda_1>0$. For a source $f\in L^2(\Omega)$, write $Gf=A^{-1}f$ for the solution. When the source is replaced by a rotated Ces\`aro mean, the gradient error is governed by Corollary~\ref{cor:compact-rotations} with $J=A^{-1/2}$.

\begin{cor}\label{cor:poisson}
Let $T$ be a Kreiss bounded operator on $L^2(\Omega)$, and let $Q_\zeta$ be the ergodic projection of $\zeta T$. For the mixed Poisson problem, put
\[
 e_n(\zeta)=\sup_{\|f\|_2\le1}
 \|\nabla G M_n(\zeta T)f-\nabla GQ_\zeta f\|_2.
\]
Then, for each fixed $\zeta\in\mathbb T$, $e_n(\zeta)\to0$. Moreover, \[\lim_{n\to \infty}\sup_{\zeta\in\mathbb T}e_n(\zeta)=\sup_{\omega\in\mathbb T}\|A^{-1/2}Q_\omega\|.\] Consequently, convergence is uniform in $\zeta$ exactly when $T$ has no eigenvalues on $\mathbb T$.
\end{cor}
\begin{proof}
The form identity gives $\|\nabla Gg\|_2=\|A^{-1/2}g\|_2$. By the Poincar\'e inequality $A^{-1/2}$ maps $L^2(\Omega)$ boundedly into $V$, which embeds compactly in $L^2(\Omega)$ by Rellich's theorem. Hence Corollary~\ref{cor:compact-rotations} can be used with $J=A^{-1/2}$. This operator is injective, so $JQ_\omega=0$ exactly when $\ker(I-\omega T)=\{0\}$.
\end{proof}

When $T$ acts on solutions themselves, assume also that $T$ preserves $\Dom A$ and that $\|A M_n(T)u\|_2\le B\|Au\|_2$ there for all $n$. Then the operator $T=2M_2(T)-I$ is $A^2$-bounded. It follows from Corollary~\ref{cor:strong-energy} that $Q_1 V\subseteq V$ and $M_n(T)u\to Q_1u$ in energy for every $u\in V$. The means are uniformly bounded on $V$, so convergence is uniform on relatively compact subsets of~$V$. In particular, this holds on $\{u\in\Dom A:\|Au\|_2\le1\}$, whose image under the isometry $A^{1/2}:V\to L^2(\Omega)$ is the image of the $L^2$ unit ball under the compact operator $A^{-1/2}$.

For $T=A(I+A)^{-1}$, the two orders of averaging agree.  This operator is a contraction in both the $L^2$- and $A^2$-norms and has no eigenvalues on the unit circle. Consequently, all $Q_\zeta$ vanish. By the spectral theorem, $\|M_n(T)\|_A=1$ for every $n$, since $t_\lambda=\lambda/(1+\lambda)\to1$ along the eigenvalues of $A$. Nevertheless, the error for unit sources satisfies $\sup_\zeta e_n(\zeta)=O(n^{-1/2})$. Indeed, uniformly in $\zeta$, we have
\[
 \frac{|M_n(\zeta t_\lambda)|}{\sqrt\lambda}
 \le \frac{1}{\sqrt\lambda}\min\!\left(1,\frac{1+\lambda}{n}\right)
 \le \sqrt{\frac{1+\lambda_1^{-1}}{n}}.
\]
The exponent is sharp already at $\zeta=1$. Along eigenvalues $\lambda_j\to\infty$, we take $n_j=\lceil1+\lambda_j\rceil$. Then $M_{n_j}(t_{\lambda_j})=(1+\lambda_j)(1-t_{\lambda_j}^{\,n_j})/n_j\to1-e^{-1}$, so $\limsup_{n\to \infty}\sqrt n\,e_n(1)\ge1-e^{-1}$.

We will illustrate the role of boundedness and the failure of the converses in Proposition~\ref{prop:interpolation} using weighted shifts.

\begin{ex}\label{ex:compare}
For the shift $S$ of Example~\ref{ex:shift}, put $Ae_k=e_k/(k+1)$. Then $AS=UA$, and $M_n(S)x\to0$ in the $A^2$-norm by strong mean ergodicity of $U$. In the $A$-completion, the shift has weights $\sqrt{(k+2)/(k+1)}$, but we have $\|M_n(S)e_0\|_A^2=(n+1)/(2n)$. Every fixed coordinate of $A^{1/2}M_n(S)e_0$ tends to zero, so these vectors have no norm limit.

For the uniform comparison, take $Ae_k=r^{2k}e_k$ with $0<r<1$. On the $A$- and $A^2$-completions, respectively, $r^{-1}U$ induces $U$ and $rU$, while $r^2U^*$ induces $rU^*$ and $U^*$. The means of $U$ and $U^*$ tend strongly to zero by the mean ergodic theorem for contractions, since both fixed spaces are trivial. Their norms, however, equal one for every $n$ by the approximate eigenvectors at $1$. As the means of $rU$ and $rU^*$ converge uniformly to zero, these two examples show that either uniform implication can fail. The failure from $A$ to~$A^2$ already occurs for a strict contraction in the original norm.
\end{ex}

We next consider operator-valued shifts of arbitrary multiplicity. On $\ell^2(\mathbb N_0,\mathcal E)$, let $T$ be a~bounded forward shift with weights $W_k\in\BB(\mathcal E)$. If $0<s<1$ and $s\|T\|<1$, put $A=\operatorname{diag}(s^{2k}I_{\mathcal E})_{k\ge0}$. Then $A^{1/2}T=sTA^{1/2}$ and $T^*A=As^2T^*$, so the induced operator is $sT$, the reduced adjoint is $s^2T^*$, and
\[
 \|M_n(T)\|_A\le\frac{1-(s\|T\|)^n}{n(1-s\|T\|)}.
\]
For $\dim\mathcal E<\infty$, $A$ is trace class. Taking $W_k=(k+2)(k+1)^{-1}I_{\mathcal E}$ recovers the shift of Example~\ref{ex:shift} in arbitrary multiplicity, with unbounded ordinary means if $\mathcal E\ne0$. Adjoining an identity summand gives a nonzero fixed space. A bounded similarity $T\mapsto VTV^{-1}$ transports the weight to $(V^{-1})^*AV^{-1}$ and any limit or reduced adjoint to its conjugate by $V$, as follows directly from the defining identities.

We now show that the Wold decomposition yields the exact error for convex combinations of powers of an isometry.

\begin{prop}\label{prop:wold}
Let $V$ be an isometry whose unitary part is its fixed space $\mathcal M$, and suppose its shift part is nonzero. Let $P$ denote the orthogonal projection onto $\mathcal M$, and $\mathcal W=\ker V^*$. For $0<r<1$, put
\[
 A=P+\sum_{k\ge0}r^{2k}P_{V^k\mathcal W}.
\]
Let $p(z)=\sum_{j\ge0}a_jz^j$ with $a_j\ge0$, $\sum_j a_j=1$ and $a_0<1$. Then, for $T=p(V)$ and $s=p(r)$, we have
\[
 \|M_n(T)-P\|_A=\frac{1-s^n}{n(1-s)},\quad
 \|M_n(T)-P\|=1,\quad M_n(T)\longrightarrow P\ \text{strongly}.
\]
Moreover, $T_A=P+\sum_{j\ge0}a_jr^{2j}V^{*j}(I-P)$.
\end{prop}

\begin{proof}
Both series defining $A$ and $p(V)$ converge in norm. On the shift part, the Wold decomposition identifies $V$ with the shift $U$ of multiplicity $\dim\mathcal W$, and $A^{1/2}$ intertwines $U$ with $rU$. Thus $T$ acts there as $p(U)$ in the original norm and as $p(rU)$ on the completion. From the estimates $\|p(rU)\|\le s$ and $\|p(U)\|\le1$, we obtain the upper bounds.

To establish equality, fix a unit wandering vector and normalize the sum of its first $N$ translates. These unit vectors are approximate eigenvectors of $U$ at $1$, and polynomial approximation in the absolutely convergent series for $p$ makes them approximate eigenvectors of $p(rU)$ at $s$ and of $p(U)$ at $1$. This gives the matching lower bounds for the means. In the Hardy space model, $1-p$ is not identically zero, so $\ker(I-p(U))=\{0\}$ and the mean ergodic theorem for contractions implies strong convergence. Finally, the identity $V^*A=A(P+r^2V^*(I-P))$ yields the adjoint formula term by term.
\end{proof}

For bounded positive injective $B$, taking adjoints in $B^{1/2}X=YB^{1/2}$ gives $X^*B^{1/2}=B^{1/2}Y^*$. Consequently, $X^*$ preserves $\Dom B^{-1/2}=\RR(B^{1/2})$, and the isometry $B^{-1/2}$ onto $\HH$ carries it to $Y^*$. For every $B$-bounded $X$, this leads to
\begin{equation}\label{eq:dual-weight}
 \|X^*\|_{B^{-1}}=\|X\|_B.
\end{equation}

For the adjoint in Proposition~\ref{prop:wold}, apply \eqref{eq:dual-weight} to $X=M_n(T)-P$. The reciprocal weight $A^{-1}$ is unbounded on the shift part, and $\|M_n(T^*)-P\|_{A^{-1}}=(1-s^n)/(n(1-s))$ for every $n$.

One trace-class weight works for both operators in the next example.

\begin{ex}\label{ex:markov}
On $L^2(\mathbb T,m)$ with normalized Haar measure let $Vf(z)=f(z^2)$ and $T=(V+V^2)/2$. The operator $T$ averages two measure-preserving transitions and $P$ denotes projection onto the constants \cite{EisnerFarkasHaaseNagel2015}. For $0<r<1$, define a diagonal weight on $e_j(z)=z^j$ by
\[
 A\mathbf 1=\mathbf 1,\quad
 Ae_{2^kq}=(1+|q|)^{-2}r^{2k}e_{2^kq}\quad(k\ge0,\ q\text{ odd}).
\]
The eigenvalues of $A$ are summable. Each nonconstant orbit is a unilateral shift, and the factor $(1+|q|)^{-2}$ is constant on it. Hence $A^{1/2}$ intertwines the shift with $r$ times itself as in Proposition~\ref{prop:wold}. The exact weighted error for $V$ is $(1-r^n)/(n(1-r))$. For $T$, the same formula holds with $r$ replaced by $s=(r+r^2)/2$, while the ordinary error equals one for both operators. The reduced adjoint of $T$ is $P+(r^2V^*+r^4V^{*2})(I-P)/2$.
\end{ex}

\section{Radial resolvent growth, rates for the weighted means and failure of convergence}\label{sec:radial}


We next examine how a loss in the Kreiss estimate affects weighted convergence.
For the weights constructed in Theorem~\ref{thm:main}, a telescoping argument in \eqref{eq:identity} gives the following error on the original unit ball:
\begin{equation}\label{eq:rate-mixed}
 \|A^{1/2}(M_n(T)-Q)\|=\frac{\|B^{1/2}(I-T^n)\|}{n}.
\end{equation}

Assume first that $T$ is Kreiss bounded, with Kreiss constant $K$. We use \eqref{eq:rate-mixed} for each rotation. Put $A_\zeta=Q_\zeta^*Q_\zeta+(I-\zeta T)^*(I-\zeta T)$. This is the injective weight in \eqref{eq:A} for $\zeta T$ and $B=I$. Since $m>n/4$ in \eqref{eq:block-power}, that estimate gives $\|T^n\|/n=O(n^{-\varepsilon_K})$ with $\varepsilon_K=-\log_2 q>0$, recovering the polynomial gap of \cite[Theorem~1.3]{Arnold} on Hilbert space. Thus \eqref{eq:rate-mixed} gives
\[
 \|A_\zeta^{1/2}(M_n(\zeta T)-Q_\zeta)\|
 =\frac{\|I-(\zeta T)^n\|}{n}\le\frac{1+\|T^n\|}{n}=O(n^{-\varepsilon_K})
\]
uniformly for $\zeta\in\mathbb T$. In Corollary~\ref{cor:compact-rotations}, the weight is fixed before the rotation is chosen.

At $\zeta=1$, this construction explains the shift example at the beginning of Section~\ref{sec:uniform}. The map $x\mapsto(Q_1x,(I-T)x)$ is an isometry from $(\HH,\|\cdot\|_{A_1})$ with dense range in the external sum $\FF\oplus\GG$, since $\HH=\FF\dotplus\GG$ and $(I-T)\GG=(I-T)\HH$. The induced operator is $I_{\FF}\oplus T|_{\GG}$, similar to $T$ by the addition isomorphism. Thus uniform ergodicity in this energy norm is equivalent to ordinary uniform ergodicity. For the unilateral shift $U$, one can also keep a compact positive weight $A$ fixed for all rotations. Since $U$ has no eigenvalues on $\mathbb T$, Corollary~\ref{cor:compact-rotations} implies that $\sup_\zeta\|A^{1/2}M_n(\zeta U)\|\to0$.

We next allow the resolvent bound to deteriorate as $|\lambda|\downarrow1$.
Formula \eqref{eq:rate-mixed} reduces the rate question to an estimate for
$\|T^n\|$. We adapt the Hilbert space argument of
\cite[Theorem~4.1]{CohenCunyEisnerLin2020} to a radial majorant,
within the resolvent setting of \cite{AlemanSuciu2016}.

\begin{thm}\label{thm:radial-growth}
Let $T\in\BB(\HH)$, where $\HH$ is a complex Hilbert space, and suppose
that $\sigma(T)\subseteq\overline{\mathbb D}$. Let
$u:(1,\infty)\to(0,\infty)$ be nonincreasing, and assume that
\[
 \|R(\lambda,T)\|\le \frac{C\,u(|\lambda|)}{|\lambda|-1},
 \quad |\lambda|>1.
\]
Write $u_m=u(1+m^{-1})$ for $m\ge1$. Then, for $n\ge4$,
\begin{equation}\label{eq:radial-integral}
 \|T^n\|\le C_1 n u_{n+1}
 \left(u_2^{-2}+\int_2^n\frac{dt}{t\,u(1+t^{-1})^2}\right)^{-1/2},
\end{equation}
where $C_1$ depends only on $C$.
\end{thm}
\begin{proof}
By the spectral assumption, the resolvent has its Neumann expansion
outside the unit disk. Parseval's identity on the circle of radius $r_m=1+1/m$ assigns the weight $r_m^{-2k-2}$ to the $k$th squared norm. This is at least $e^{-2}$ for $0\le k<m$, so
\[
 \sum_{k=0}^{m-1}\|T^kx\|^2\le C_2m^2u_m^2\|x\|^2,
 \quad x\in\HH,\quad m\ge1.
\]
The same estimate holds for $T^*$, since its resolvent has the same
radial majorant. Fix $n\ge4$ and integers $1\le p<q\le n$. For
$x,y\in\HH$, we have
\[
 (q-p)\langle T^nx,y\rangle
 =\sum_{k=p}^{q-1}\langle T^{n-k}x,T^{*k}y\rangle.
\]
By the Cauchy--Schwarz inequality, together with the estimate for $T^*$ with $m=q$, we obtain, upon taking the supremum over unit vectors $y$,
\[
 \frac{(q-p)^2}{q^2u_q^2}\|T^nx\|^2
 \le C_2\sum_{k=p}^{q-1}\|T^{n-k}x\|^2.
\]
On the dyadic intervals $p=2^{j-1}$, $q=2^j$, with
$1\le j\le\lfloor\log_2n\rfloor$, the indices $n-k$ run through disjoint sets.
Summing the estimates therefore yields
\[
 \|T^nx\|^2\sum_{j=1}^{\lfloor\log_2n\rfloor}u_{2^j}^{-2}
 \le C_3\sum_{k=0}^{n}\|T^kx\|^2
 \le C_4(n+1)^2u_{n+1}^2\|x\|^2.
\]
The supremum over unit vectors $x$ establishes the dyadic estimate.
To pass to the stated form, note that
$f(t)=u(1+t^{-1})^{-2}$ is nonincreasing. If
$m=\lfloor\log_2 n\rfloor$ and
$S_m=\sum_{j=1}^m f(2^j)$, then comparison on the dyadic
intervals implies that
\[
 (\log 2)S_m\le f(2)+\int_2^n\frac{f(t)}t\,dt
 \le(1+\log 2)S_m.
\]
This proves \eqref{eq:radial-integral}.
\end{proof}

Since $u_{2^j}\le u_{n+1}$ for $2^j\le n$, it follows from the dyadic bound that $\|T^n\|=O(nu_{n+1}^2/\sqrt{\log(n+2)})$. For logarithmic losses below, we retain the integral form.

\begin{cor}\label{cor:log-resolvent}
Let $T \in \mathcal{B}(\HH)$, and suppose that $\sigma(T)\subseteq\overline{\mathbb D}$. Assume that, for some $0\le\theta<1/4$ and some $C>0$,
\[
 \|R(\lambda,T)\|\le\frac{C}{|\lambda|-1}
 \left(\log\left(e+\frac1{|\lambda|-1}\right)\right)^\theta,
 \quad |\lambda|>1.
\]
Then $\|T^n\|=O(n(\log(n+2))^{2\theta-1/2})$. If $\FF+\GG$ is a closed direct sum, every projection $Q$ of Theorem~\ref{thm:main} is realized by a weight for which
\[
 \|A^{1/2}(M_n(T)-Q)\|=O((\log(n+2))^{2\theta-1/2}).
\]
On a separable space, the weight can be chosen so that the same estimate holds in trace norm.
\end{cor}

\begin{proof}
Set $u(1+1/t)=(\log(e+t))^\theta$ in Theorem~\ref{thm:radial-growth}. The integral, together with the constant term, is comparable to $(\log(n+2))^{1-2\theta}$, as follows by integrating $1/[t(\log t)^{2\theta}]$ over $t\ge2$. Formula \eqref{eq:rate-mixed} gives the second assertion. For the trace norm, the equality of moduli in the proof of Theorem~\ref{thm:main} bounds the error by $\|B^{1/2}\|_1(1+\|T^n\|)/n$. This completes the proof.
\end{proof}

The weight chosen for $Q$ also gives convergence to $Q$ for the Abel means $E_t=(t-1)R(t,T)$ as $t\downarrow1$. Indeed, for $t>1$, the partial sums of the norm-convergent resolvent series, normalized at $1$, give $E_t\in\mathcal P_1(T)$. Since $(I-T)E_t=(t-1)(I-E_t)$, from the logarithmic estimate in Corollary~\ref{cor:log-resolvent} we infer that $\|(I-T)E_t\|\to0$. Applying \eqref{eq:identity} with $S=E_t$, we obtain $\|A^{1/2}(E_t-Q)\|\to0$.

If $E_t$ remains bounded as $t\downarrow1$, then the geometric hypothesis of the corollary is automatically satisfied. Indeed, $E_t$ fixes $\FF$, and the identity above gives strong convergence to zero on $\RR(I-T)$ and hence on $\GG$. It follows that $\FF\cap\GG=\{0\}$. For any $x\in\HH$, we take a weak cluster point $y$ of $E_t x$ as $t\downarrow1$. Since $(I-T)E_t=E_t(I-T)$ and $I-E_t=(I-T)R(t,T)$, we have $y\in\FF$ and $x-y\in\GG$. Hence, $\HH=\FF\dotplus\GG$, and we may apply \eqref{eq:rate-mixed} again with $B=I$.

In Example~\ref{ex:shift}, $\FF+\GG$ was closed, and several weighted limits were possible. We conclude the paper by showing that an arbitrarily slow loss in the Kreiss bound can destroy closedness and preclude every bounded weighted limit projection.

\begin{ex}\label{ex:log-resolvent-no-sum}
On $\HH=\bigoplus_{j\ge1}\mathbb C^2$, let us put $T=\bigoplus_{j\ge1} T_j$, where
\[
 T_j=\begin{pmatrix}1&\delta_j b_j\\0&1-\delta_j\end{pmatrix},
 \quad 0<\delta_j<1,\quad 0<b_j\uparrow\infty,\quad
 \sup_{j \geq 1}\delta_j b_j<\infty.
\]
Then $T$ is bounded and $\FF$ is the orthogonal sum of the first-coordinate axes. Since $(I-T_j)(x,y)=\delta_j y(-b_j,1)$, the range of $I-T$ is contained in $\bigoplus_{j\geq 1}\mathbb C(-b_j,1)$ and contains all finitely supported vectors of this sum. Thus $\GG=\bigoplus_{j\geq 1}\mathbb C(-b_j,1)$. We have $\FF\cap\GG=\{0\}$, but the unit vector $(1,0)$ in the $j$th block has distance $(1+b_j^2)^{-1/2}\to0$ from $\GG$. It follows that $\FF+\GG$ is not closed. On each block, both $T_j^n$ and $M_n(T_j)$ converge to $P_j(x,y)=(x+b_jy,0)$. Consequently, $\sup_{n \geq 1}\|M_n(T)\|\ge\|P_j\|=\sqrt{1+b_j^2}$ for every $j$.

For $|\lambda|=1+\varepsilon>1$, the off-diagonal entry of $(\lambda I-T_j)^{-1}$ equals $\delta_jb_j/[(\lambda-1)(\lambda-1+\delta_j)]$. Since $|\lambda-1+\delta_j|\ge\varepsilon+\delta_j$, the block inverses are uniformly bounded for fixed $\varepsilon$. Thus, $\sigma(T)\subseteq\overline{\mathbb D}$ and
\[
 \varepsilon\|R(\lambda,T)\|\le 2+\sup_{j\geq 1}
      \frac{\delta_jb_j}{\varepsilon+\delta_j}.
\]
At $\lambda=1+\delta_j$, the scaled off-diagonal entry equals $b_j/2$, so the ordinary Kreiss bound cannot hold for $T$.

First, take $\delta_j=2^{-j}$ and $b_j=j^\theta$ with $0<\theta<1/4$. For $0<\varepsilon<1/2$, split the supremum at $m=\lfloor\log_2(1/\varepsilon)\rfloor$. The terms with $j\le m$ are at most $m^\theta$, and for $j=m+k$, $k\ge1$, they are at most $2^{1-k}(m+k)^\theta$. Since $\sup_{k\ge1}2^{-k}(1+k)^\theta<\infty$, this gives $O(m^\theta)$. For $\varepsilon\ge1/2$, the supremum is bounded. This proves the resolvent bound in Corollary~\ref{cor:log-resolvent}. The off-diagonal entry of $T_j^n$ is $b_j[1-(1-\delta_j)^n]\le b_j\min(1,n\delta_j)$. Splitting at $\lfloor\log_2 n\rfloor$ now leads to the conclusion that $\|T^n\|=O((\log(n+2))^\theta)$.

Now prescribe any $h:(0,\infty)\to[1,\infty)$ with $h(\varepsilon)\to\infty$ as $\varepsilon\downarrow0$. Let us choose $0<t_j\le2^{-j}$ so that $h(\varepsilon)\ge j$ for every $0<\varepsilon\le t_j$. Put $b_j=j$ and $\delta_j=t_j/j$. For $\varepsilon\le t_j$, we have $j\delta_j/(\varepsilon+\delta_j)\le j\le h(\varepsilon)$. For $\varepsilon>t_j$, the same term is at most $t_j/\varepsilon<1$. Taking the supremum leads to $\varepsilon\|R(\lambda,T)\|\le 2+h(\varepsilon)$. Also, for each integer $N\ge1$, the power formula yields
\[
 \frac{\|T^n\|}{n}\le\frac1n+\sup_j\min(j/n,t_j)
 \le\frac1n+\max(N/n,2^{-N}).
\]
Letting $n\to\infty$ and then $N\to\infty$ gives $\|T^n\|/n\to0$. Theorem~\ref{thm:cesaro} now applies to both constructions. The block limits also provide a direct proof. If the means had a pointwise limit $P\in\BB(\HH)$ for a bounded injective weight, then $P$ would agree with $P_j$ on each block by uniqueness of the weighted limit there. This is impossible, because $\|P_j\|\to\infty$.
\end{ex}







\end{document}